\documentclass[12pt, reqno]{amsart}
\usepackage[margin=1in]{geometry}
\usepackage{amsmath,amssymb,amsthm,mathtools}
\usepackage{enumitem}
\usepackage{microtype}
\usepackage{amsmath, amsthm, amscd, amsfonts, amssymb, graphicx, color}
\usepackage[bookmarksnumbered, colorlinks, plainpages]{hyperref}
\usepackage{graphicx}
\usepackage{color}
\usepackage{CJK}
\usepackage{enumerate}
\usepackage{setspace}
\usepackage{cite}
\newtheorem{theorem}{Theorem}[section]
\newtheorem{lemma}[theorem]{Lemma}

\newtheorem{corollary}[theorem]{Corollary}
\theoremstyle{definition}

\theoremstyle{remark}

\numberwithin{equation}{section}
\begin{document}
%\begin{CJK*}{GBK}{song}

\title{The Orlicz Brunn--Minkowski Inequality for C-Coconvex Sets}
\author[W. Shi, H. Jin ]{  
W\lowercase{enqian} S\lowercase{hi}, 
H\lowercase{ailin} J\lowercase{in}
\\ \\
  D\lowercase{epartment of}
M\lowercase{athematics}\\ S\lowercase{uzhou} U\lowercase{niversity
of} S\lowercase{cience and} T\lowercase{echnology,}\\
S\lowercase{uzhou,} 215009 C\lowercase{hina}}
\begin{abstract}
    In this paper, we extend the $L_p$ Brunn--Minkowski theory for $C$-coconvex sets to the Orlicz setting. We introduce an Orlicz co-sum and the corresponding Orlicz mixed volume, and establish the Orlicz Minkowski and Brunn--Minkowski inequalities for $C$-coconvex sets. Moreover, under suitable assumptions, we prove the equivalence between these two inequalities. Our results provide a generalization of the $L_p$ Brunn--Minkowski theory for $C$-coconvex sets.

\end{abstract}

%\thanks{$\dag$: Project supported by National Nature Science Foundation of China No. 12071334 and No. 12071277.}
%\thanks{Corresponding author: Hailin Jin}
\thanks{\textbf{E-mail:} {\emph{1261312072@qq.com 
jinhailin17@163.com}}}

\maketitle

\section{Introduction}

The Brunn--Minkowski theory is one of the fundamental branches of convex
geometry. It originates from the classical Brunn--Minkowski inequality,
which describes the relationship between the volume of convex bodies and
their Minkowski addition. Let $K,L\subset\mathbb{R}^n$ be convex bodies.
 The classical Brunn--Minkowski inequality
asserts that
\begin{equation}\label{eq:classical-BM}
V_n(K+L)^{1/n}
\geq
V_n(K)^{1/n}
+V_n(L)^{1/n},
\end{equation}
where $V_n$ denotes the $n$-dimensional Lebesgue volume and $+$ denotes
the usual Minkowski addition. Equality holds if and only if $K$ and $L$
are homothetic, provided that both bodies have nonempty interiors.

The Brunn--Minkowski inequality is closely related to the theory of
mixed volumes. In particular, Minkowski's first inequality states that
\[
V(K,...,K,L)^n
\geq
V_n(K)^{n-1}V_n(L).
\]
where $V(K,...,K,L)$ denotes the mixed volume of $n-1$ copies of $K$
and one copy of $L$. Equality holds if and only if $K$ and $L$ are
homothetic.

These inequalities, together with the Aleksandrov--Fenchel
inequality, form the foundation of the classical Brunn--Minkowski
theory; see, for example, Schneider \cite{Schneider2014} and Gardner
\cite{Gardner2002}.

A major development of the classical theory is the $L_p$
Brunn--Minkowski theory. Firey \cite{Firey1962} introduced the
$L_p$ addition of convex bodies, which replaces the linear combination
of support functions by a nonlinear combination. For convex bodies
containing the origin in their interiors and $p\geq 1$, the $L_p$
addition is characterized by
\[
h(K+_p L,u)^p
=
h(K,u)^p+h(L,u)^p,
\qquad u\in S^{n-1}.
\]
Building on Firey's operation, Lutwak \cite{Lutwak1993,Lutwak1996}
developed the $L_p$ Brunn--Minkowski theory and established fundamental
$L_p$ volume and mixed-volume inequalities. In particular, the
$L_p$ Brunn--Minkowski inequality takes the form
\[
V_n(K+_p L)^{p/n}
\geq
V_n(K)^{p/n}
+V_n(L)^{p/n}.
\]
For the usual range $p\geq 1$, this inequality generalizes
\eqref{eq:classical-BM}, which is recovered when $p=1$.
The $L_p$ Minkowski inequality provides the corresponding mixed-volume
inequality and plays an important role in the $L_p$ Minkowski problem.

Another important extension is the Orlicz Brunn--Minkowski theory.
The Orlicz theory generalizes the $L_p$ theory in much the same way
that Orlicz spaces generalize the classical $L_p$ spaces.  Lutwak, Yang and Zhang\cite{LutwakYangZhang2010a,LutwakYangZhang2010b} made important contributions to Orlicz convex geometry. In particular, they introduced and studied Orlicz projection bodies and Orlicz centroid bodies, and established the corresponding affine isoperimetric and projection inequalities. Gardner, Hug and Weil \cite{GardnerHugWeil2014} subsequently
developed a general framework for Orlicz addition and established
Orlicz Brunn--Minkowski and Orlicz Minkowski inequalities.
Further forms of the Orlicz Brunn--Minkowski inequality and the
corresponding mixed-volume inequalities were studied by Xi, Jin and
Leng \cite{XiJinLeng2014}.

In the Orlicz setting, the power function $t^p$ is replaced by
a suitable Orlicz function. In the classical convex-body setting,
the Orlicz addition is formulated in terms of convex Orlicz
functions. In contrast, for $C$-coconvex sets, the support function
$\bar h(A,\cdot)$ is concave on $\operatorname{int}C^\circ$.
This motivates the use of increasing concave functions in the
present paper. Thus, the choice of the Orlicz functions in our
setting is adapted to the geometric structure of $C$-coconvex sets. For example, an Orlicz addition of
two convex bodies can be defined implicitly through an equation of
the form
\[
\varphi\left(
\frac{h(K,u)}{h(K+_{\varphi}L,u)}
\right)
+
\varphi\left(
\frac{h(L,u)}{h(K+_{\varphi}L,u)}
\right)
=1.
\]
This construction includes the $L_p$ addition as a special case for
appropriate choices of $\varphi$. Thus, the Orlicz Brunn--Minkowski
theory provides a flexible framework for extending geometric
inequalities beyond the power-function setting.

In recent years, considerable attention has also been devoted to
Brunn--Minkowski-type inequalities for complements of convex sets.
A particularly important class in this direction is the class of
$coconvex$ sets. Let $C\subset\mathbb{R}^n$ be a pointed closed convex
cone with nonempty interior and vertex at the origin. A set of the
form
\[
A=C\setminus K,
\]
where $K\subset C$ is closed and convex and $V_n(A)$ is finite and
positive, is called a $C$-coconvex set. The natural addition in this
setting is not the usual Minkowski addition of $A$ and $B$, but the
co-sum defined by
\[
A\oplus B
=
C\setminus(K_A+K_B),
\]
where $K_A=C\setminus A$ and $K_B=C\setminus B$.

The Brunn--Minkowski theory for coconvex sets was developed from
the work of Khovanski\u{\i} and Timorin \cite{KhovanskiiTimorin2014}.
Schneider \cite{Schneider2018} established a Brunn--Minkowski theory
for $C$-coconvex sets of finite volume. In contrast to the classical
Brunn--Minkowski inequality for convex bodies, the corresponding
inequality for $C$-coconvex sets has the reverse direction. More
precisely, for $C$-coconvex sets $A_1,A_2$,
\begin{equation*}
V_n(A_1\oplus A_2)^{1/n}
\leq
V_n(A_1)^{1/n}
+ V_n(A_2)^{1/n}.
\end{equation*}
Equality holds if and only if $A_1$ and $A_2$ are positive dilates
of each other. Schneider also introduced mixed volumes for
$C$-coconvex sets and established the corresponding Minkowski
inequality
\begin{equation*}
\overline{V}_1(A_1,A_2)^n
\leq
V_n(A_1)^{n-1}V_n(A_2),
\end{equation*}
where $\overline{V}_1(A_1,A_2)$ denotes the first mixed volume of $A_1$ and
$A_2$. These results provide the basic framework for the
Brunn--Minkowski theory of $C$-coconvex sets.

A natural question is whether the classical theory for $C$-coconvex
sets admits an $L_p$ extension, analogous to the $L_p$
Brunn--Minkowski theory for convex bodies. This question was
investigated by Yang, Ye and Zhu \cite{YangYeZhu2022}. For
$0<p<1$, they introduced the $p$-co-sum of two $C$-coconvex sets
through the relation
\begin{equation*}
\overline{h}(A_1\oplus_p A_2,u)^p
=
\overline{h}(A_1,u)^p+\overline{h}(A_2,u)^p,
\qquad u\in\Omega_C,
\end{equation*}
where $\overline{h}(A,\cdot)$ is the support function associated with a
$C$-coconvex set. They proved the $L_p$ Brunn--Minkowski inequality
\begin{equation*}
V_n(A_1\oplus_p A_2)^{p/n}
\leq
V_n(A_1)^{p/n}+V_n(A_2)^{p/n},
\qquad 0<p<1.
\end{equation*}
Equality holds if and only if $A_1$ and $A_2$ are positive
dilates of each other. They also established the corresponding
$L_p$ Minkowski inequality
\begin{equation*}
\overline{V}_p(A_1,A_2)
\leq
V_n(A_1)^{(n-p)/n}V_n(A_2)^{p/n},
\qquad 0<p<1,
\end{equation*}
under the assumptions specified in their work.

The preceding developments naturally lead to the question of
whether the $L_p$ Brunn--Minkowski inequalities
for $C$-coconvex sets can be unified and extended to an Orlicz
setting. The purpose of the present paper is to develop an
Orlicz Brunn--Minkowski theory for $C$-coconvex sets. More precisely, we introduce an Orlicz co-sum by replacing the
power functions appearing in the definition of the $p$-co-sum
with suitable strictly increasing concave functions and
incorporating positive weighting coefficients. This choice is
consistent with the reversed direction of the Brunn--Minkowski
inequality in the coconvex setting.

Let $\varphi_1,\varphi_2:[0,\infty)\to[0,\infty)$ be
continuous, strictly increasing, and strictly concave functions
satisfying $\varphi_i(0)=0$, $i=1,2$.
Moreover, assume that
$\lim_{t\to\infty}\varphi_i(t)=+\infty, i=1,2.$

Let $\alpha,\beta>0$
satisfy the normalization condition $\alpha\varphi_1(1)+\beta\varphi_2(1)=1,$
and write
$\varphi=(\alpha\varphi_1,\beta\varphi_2).$

For two $C$-coconvex sets $A_1$ and $A_2$, we define their
Orlicz co-sum $A_1\oplus_\varphi A_2$ through its support
function by
\[
\begin{aligned}
\bar h(A_1\oplus_\varphi A_2,u)
=\inf\bigg\{\tau>0:\,
&\alpha\varphi_1\left(
\frac{\bar h(A_1,u)}{\tau}
\right)+\beta\varphi_2\left(
\frac{\bar h(A_2,u)}{\tau}
\right)
\leq 1
\bigg\},
\qquad u\in\Omega_C.
\end{aligned}
\]

Under suitable assumptions on the functions, this definition includes the weighted $L_p$ co-sum as a special case. In particular, choosing
\[
\varphi_1(t)=\varphi_2(t)=t^p,
\qquad
\alpha=1-\lambda,\quad \beta=\lambda,
\qquad 0<p<1,\quad 0<\lambda<1,
\]
recovers the weighted $L_p$ co-sum.

We also introduce the corresponding Orlicz mixed volume and
establish an Orlicz Minkowski inequality for $C$-coconvex sets.
Combining this inequality with the integral representation of
volume yields the Orlicz Brunn--Minkowski inequality. In addition,
we investigate the conditions under which the Orlicz co-sum
defines a $C$-coconvex set of finite positive volume. These
results extend the classical and $L_p$ Brunn--Minkowski theories
for $C$-coconvex sets and provide a unified framework for further
investigations of geometric inequalities in the Orlicz setting.

Furthermore, under suitable differentiability, admissibility,
and first-variation assumptions, we establish the equivalence
between the corresponding Orlicz Minkowski inequality and
Orlicz Brunn--Minkowski inequality in the special case where
the two Orlicz functions coincide.

\section{Preliminaries}

Throughout this paper, we work in the $n$-dimensional Euclidean
space $\mathbb{R}^n$ with the standard inner product
$\langle\cdot,\cdot\rangle$ and norm $\|\cdot\|$. We denote by
$S^{n-1}$ the unit sphere in $\mathbb{R}^n$, by $B^n$ the unit
ball, and by $V_n$ the $n$-dimensional Lebesgue volume.
The symbol $\mathcal{H}^{n-1}$ denotes the
$(n-1)$-dimensional Hausdorff measure.

\subsection{Convex cones and $C$-coconvex sets}
\leavevmode
\vspace{0.3cm}

Let $C\subset\mathbb{R}^n$ be a pointed closed convex cone with
vertex at the origin $o$ and nonempty interior. The polar cone
of $C$ is defined by
\[
C^\circ
=
\{u\in\mathbb{R}^n:
\langle u,x\rangle\leq 0
\text{ for all }x\in C\}.
\]
We write
\[
\Omega_C=S^{n-1}\cap\operatorname{int}C^\circ.
\]
Since $C$ is pointed, the polar cone $C^\circ$ has nonempty
interior, and consequently $\Omega_C$ is nonempty.

A closed convex set $K\subset C$ is called $C$-close if
\[
0<V_n(C\setminus K)<\infty.
\]
In this case, the set
\[
A=C\setminus K
\]
is called a $C$-coconvex set, and we write
\[
A^\bullet=C\setminus A=K.
\]
Thus, a $C$-coconvex set is the complement, relative to $C$,
of a closed convex set contained in $C$, and it has positive
finite volume.

A $C$-close set $K$ is called $C$-full if $C\setminus K$
is bounded and nonempty. Clearly, every $C$-full set is
$C$-close, but the converse does not necessarily hold.

For a $C$-coconvex set $A=C\setminus A^\bullet$, we use the
notation
\[
V_n(A)=V_n(C\setminus A^\bullet).
\]
If $\alpha>0$, the dilation of $A$ is defined by
\[
\alpha A=\{\alpha x:x\in A\}.
\]
The volume is homogeneous of degree $n$, that is,
\begin{equation*}
V_n(\alpha A)=\alpha^n V_n(A).
\end{equation*}

\subsection{Co-sums and support functions}
\leavevmode
\vspace{0.3cm}

Let $A_1=C\setminus A_1^\bullet$ and
$A_2=C\setminus A_2^\bullet$ be two $C$-coconvex sets.
Their co-sum is defined by
\begin{equation*}
A_1\oplus A_2
=
C\setminus(A_1^\bullet+A_2^\bullet),
\end{equation*}
where $+$ denotes the usual Minkowski addition of convex sets.
More generally, for $\alpha,\beta\geq0$, not both zero, we
define
\[
\alpha A_1\oplus\beta A_2
=
C\setminus(\alpha A_1^\bullet+\beta A_2^\bullet).
\]
The co-sum is the natural addition operation for
$C$-coconvex sets. In particular, it is compatible with
dilations and satisfies
\[
\alpha(A_1\oplus A_2)
=
\alpha A_1\oplus\alpha A_2.
\]

For a nonempty closed convex set $K\subset\mathbb{R}^n$,
its support function is defined by
\[
h(K,u)=\sup_{x\in K}\langle x,u\rangle,
\qquad u\in\mathbb{R}^n.
\]

For a $C$-close set $A^\bullet\subset C$, its support
function is finite on $\operatorname{int}C^\circ$.
Following Schneider \cite{Schneider2018}, we define the
support function of the $C$-coconvex set
$A=C\setminus A^\bullet$ by
\begin{equation*}
\bar h(A,u)=-h(A^\bullet,u),
\qquad
u\in\operatorname{int}C^\circ.
\end{equation*}
In particular, we use its restriction to
$\Omega_C=S^{n-1}\cap\operatorname{int}C^\circ$
in the integral formulas.

Since $A^\bullet\subset C$ and $u\in\operatorname{int}C^\circ$,
we have
\[
h(A^\bullet,u)<0,
\qquad
\overline{h}(A,u)>0,
\qquad u\in\Omega_C.
\]

The function $\bar h(A,\cdot)$ is positively homogeneous
of degree one and concave on $\operatorname{int}C^\circ$.
Indeed, since the support function of a convex set is
convex, its negative is concave. Thus, for
$u,v\in\operatorname{int}C^\circ$ and $t\in[0,1]$,
\begin{equation*}
\bar h(A,tu+(1-t)v)
\geq
t\bar h(A,u)+(1-t)\bar h(A,v).
\end{equation*}

The support function of a co-sum is additive:
\begin{equation*}
\overline{h}(A_1\oplus A_2,u)
=
\overline{h}(A_1,u)+\overline{h}(A_2,u),
\qquad u\in\Omega_C.
\end{equation*}
More generally,
\[
\overline{h}(\alpha A_1\oplus\beta A_2,u)
=
\alpha\overline{h}(A_1,u)+\beta\overline{h}(A_2,u).
\]

For a function $f:\Omega_C\to[0,\infty)$, we define its
associated Wulff shape by
\begin{equation*}
[f]
=
C\cap
\bigcap_{u\in\Omega_C}
\{x\in\mathbb{R}^n:
\langle x,u\rangle\leq-f(u)\}.
\end{equation*}

By construction, $[f]$ is a closed convex subset of $C$.
Moreover, its support function satisfies
\[
h([f],u)\leq -f(u),
\qquad u\in\Omega_C.
\]
When $f$ admits the corresponding Wulff representation,
equality holds and hence
\[
-h([f],u)=f(u),
\qquad u\in\Omega_C.
\]
The required representation property will be verified
for the Orlicz co-sum in Section~3.

\subsection{Surface area measures}
\leavevmode
\vspace{0.3cm}

Let $K\subset C$ be a $C$-close set. For a point
$x\in\partial K\cap\operatorname{int}C$ at which the
outer unit normal is uniquely determined, denote this
normal by $\nu_K(x)$. Since the boundary of a convex
set is differentiable at $\mathcal{H}^{n-1}$-almost
every boundary point, the surface area measure of $K$
can be defined on $\Omega_C$.

For a Borel set $\eta\subset\Omega_C$, let
\[
\tau(K,\eta)
=
\{x\in\partial K\cap\operatorname{int}C:
\nu_K(x)\in\eta\}.
\]
The surface area measure is defined by
\begin{equation*}
S_{n-1}(K,\eta)
=
\mathcal{H}^{n-1}(\tau(K,\eta)).
\end{equation*}
For a $C$-coconvex set $A=C\setminus A^\bullet$, we
write
\[
\overline{S}_{n-1}(A,\cdot)
=
S_{n-1}(A^\bullet,\cdot).
\]
This is a Borel measure on $\Omega_C$. In general, its
total measure need not be finite, although it is locally
finite on $\Omega_C$.

The support function and the surface area measure are
the two basic ingredients in the integral representation
of the volume of a $C$-coconvex set.

\subsection{The volume representation}
\leavevmode
\vspace{0.3cm}

For every $C$-coconvex set $A$, its volume has the
following integral representation:
\begin{equation}
V_n(A)=\frac{1}{n}\int_{\Omega_C}\overline{h}(A,u)\,d\overline{S}_{n-1}(A,u),
\label{eq1}
\end{equation}
The integral is finite because $A$ has finite volume.

Formula \eqref{eq1} is the counterpart
of the classical volume formula for convex bodies.
It will be used repeatedly in the proofs of the
Orlicz Minkowski inequality and the Orlicz
Brunn--Minkowski inequality.

\subsection{Mixed volumes and the Minkowski inequality}
\leavevmode
\vspace{0.3cm}

For two $C$-coconvex sets $A$ and $B$ with finite positive
volumes, their first mixed volume is defined by
\begin{equation*}
\overline{V}_1(A,B)
=
\frac{1}{n}
\int_{\Omega_C}
\overline{h}(B,u)\,
d\overline{S}_{n-1}(A,u).
\end{equation*}
By the classical Minkowski inequality for
$C$-coconvex sets, this integral is finite and satisfies
\[
\overline{V}_1(A,B)
\leq
V_n(A)^{\frac{n-1}{n}}
V_n(B)^{\frac{1}{n}}.
\]
In particular,
\[
\overline{V}_1(A,A)=V_n(A).
\]
The first mixed volume is homogeneous in its second
argument. The classical Minkowski inequality for
$C$-coconvex sets, established by Schneider
\cite{Schneider2018}, states that
\begin{equation}\label{eq:coconvex-minkowski-prelim}
\overline{V}_1(A,B)^n
\leq
V_n(A)^{n-1}V_n(B).
\end{equation}
Equality holds if and only if
\[
A=\alpha B,\qquad \alpha>0.
\]
under the hypotheses of the
coconvex Minkowski inequality.

The inequality \eqref{eq:coconvex-minkowski-prelim}
is an important tool in the development of the
Orlicz theory. In particular, it will be combined
with Jensen's inequality for concave functions to
derive the Orlicz Minkowski inequality.

\subsection{$L_p$ co-sums and Orlicz functions}
\leavevmode
\vspace{0.3cm}

We briefly recall the unweighted $L_p$ co-sum of
$C$-coconvex sets. Let $A_1,A_2$ be $C$-coconvex sets and
$0<p<1$. Their $p$-co-sum is defined through the
support function
\begin{equation*}
\overline{h}(A_1\oplus_p A_2,u)
=
\left(
\overline{h}(A_1,u)^p+\overline{h}(A_2,u)^p
\right)^{1/p},
\qquad u\in\Omega_C.
\end{equation*}
Yang, Ye and Zhu \cite{YangYeZhu2022} proved that
\begin{equation*}
V_n(A_1\oplus_p
 A_2)^{p/n}
\leq
V_n(A_1)^{p/n}
+ V_n(A_2)^{p/n},
\end{equation*}
for $0<p<1$. At the endpoint $p=1$, the defining operation formally
reduces to the ordinary co-sum, and the corresponding
inequality becomes the classical coconvex
Brunn--Minkowski inequality.

\section{Orlicz Co-sums of $C$-coconvex Sets}

Let
\[
\varphi_1,\varphi_2:[0,\infty)\to[0,\infty)
\]
be continuous, strictly increasing, and strictly concave functions satisfying
\[
\varphi_1(0)=\varphi_2(0)=0.
\]
Moreover, assume that
\[
\lim_{t\to\infty}\varphi_i(t)=\infty,
\qquad i=1,2.
\]
Let \(\alpha,\beta>0\) satisfy the normalization condition
\[
\alpha\varphi_1(1)+\beta\varphi_2(1)=1.
\]

Let $A_1,A_2$ be two $C$-coconvex sets. We define their
Orlicz co-sum by
\[
A_\varphi=A_1\oplus_\varphi A_2,
\qquad
\varphi=(\alpha\varphi_1,\beta\varphi_2).
\]
Its support function is defined by
\[
\begin{aligned}
\bar h(A_\varphi,u)=\inf\bigg\{\tau>0:\,
&\alpha\varphi_1\left(
\frac{\bar h(A_1,u)}{\tau}
\right)+\beta\varphi_2\left(
\frac{\bar h(A_2,u)}{\tau}
\right)
\leq 1
\bigg\},
\qquad u\in\Omega_C.
\end{aligned}
\]

Equivalently, for every $u\in\Omega_C$, the support function
$\overline{h}(A_1\oplus_\varphi A_2,u)$ is the unique positive
number $r$ satisfying
\begin{equation}
\alpha\varphi_1\left(
\frac{\overline{h}(A_1,u)}
{r}
\right)
+
\beta\varphi_2\left(
\frac{\overline{h}(A_2,u)}
{r}
\right)
=1,
\qquad u\in\Omega_C.
\label{eq:orlicz-cosum}
\end{equation}
For convenience, we extend the definition of
$\bar h(A_\varphi,\cdot)$ to
$\operatorname{int}C^\circ$ by the same implicit equation
\eqref{eq:orlicz-cosum}. The existence and uniqueness
of the corresponding positive solution follow from
the same argument as in Lemma~\ref{lem:unique-root}.

\subsection{Basic Properties of Orlicz Co-Sums}
\leavevmode
\vspace{0.3cm}

\medskip

\noindent

\begin{lemma}\label{lem:unique-root}
For every $u\in\Omega_C$, there exists a unique positive number $r$ such that
\[
\alpha\varphi_1\left(\frac{\overline{h}(A_1,u)}{r}\right)
+\beta\varphi_2\left(\frac{\overline{h}(A_2,u)}{r}\right)=1.
\]
Moreover, this number is equal to $\overline{h}(A_\varphi,u)$.
\end{lemma}
\medskip

\noindent
\textit{Proof.}
Fix $u\in\Omega_C$, and put
\[
a_1=\overline{h}(A_1,u),\qquad a_2=\overline{h}(A_2,u).
\]
Consider the function
\[
f(r)=
\alpha\varphi_1\left(\frac{a_1}{r}\right)
+\beta\varphi_2\left(\frac{a_2}{r}\right),
\qquad r>0.
\]
Since $\varphi_1$ and $\varphi_2$ are continuous and
strictly increasing, and $a_1,a_2>0$, the function
$f$ is continuous and strictly decreasing on $(0,\infty)$.

Moreover, by the assumptions on $\varphi_1$ and $\varphi_2$, we have
\[
\lim_{r\to0^+}f(r)=+\infty
\]
and
\[
\lim_{r\to\infty}f(r)=0.
\]
Therefore, by the intermediate value theorem, there exists a unique $r_0>0$ such that
\[
f(r_0)=1.
\]
By the definition of the Orlicz co-sum, the set
\[
\left\{r>0:f(r)\leq1\right\}
\]
is precisely $[r_0,\infty)$. Consequently,
\[
\overline{h}(A_\varphi,u)=\inf{r>0:f(r)\leq1}=r_0.
\]
This completes the proof. 

\hfill$\square$

\medskip

By the positive one-homogeneity of the support functions of $A_1$ and $A_2$, we have
\[
\overline{h}(A_i,tu)=t \overline{h}(A_i,u),
\qquad i=1,2,\quad t>0.
\]
For $u\in\Omega_C$ and $t>0$, let
\[
r=t \overline{h}(A_\varphi,u).
\]
Then
\[
\begin{aligned}
&\alpha\varphi_1\left(
\frac{\overline{h}(A_1,tu)}{r}
\right)
+\beta\varphi_2\left(
\frac{\overline{h}(A_2,tu)}{r}
\right)\\
&=
\alpha\varphi_1\left(
\frac{t \overline{h}(A_1,u)}{t \overline{h}(A_\varphi,u)}
\right)
+\beta\varphi_2\left(
\frac{t \overline{h}(A_2,u)}{t \overline{h}(A_\varphi,u)}
\right)\\
&=1.
\end{aligned}
\]
By Lemma 3.1 and the uniqueness of the positive solution, we obtain
\[
\overline{h}(A_\varphi,tu)=t \overline{h}(A_\varphi,u),
\qquad t>0.
\]
Thus, $\bar h(A_\varphi,\cdot)$ is positively
one-homogeneous on $\operatorname{int}C^\circ$.

We next prove the concavity of
$\overline{h}(A_\varphi,\cdot)$.

\medskip

\noindent
\begin{lemma}\label{lem:orlicz-concavity}
The function $\bar h(A_\varphi,\cdot)$ is concave on
$\operatorname{int}C^\circ$.
\end{lemma}

\begin{proof}
Take $u_1,u_2\in\operatorname{int}C^\circ$, and let
\[
u_\theta=\theta u_1+(1-\theta)u_2,
\qquad 0<\theta<1.
\]
Denote
\[
r_1=\bar h(A_\varphi,u_1),
\qquad
r_2=\bar h(A_\varphi,u_2),
\]
and let
\[
r_\theta=\theta r_1+(1-\theta)r_2.
\]

Since both $\bar h(A_1,\cdot)$ and $\bar h(A_2,\cdot)$ are concave
functions, we have
\[
\bar h(A_1,u_\theta)
\geq
\theta\bar h(A_1,u_1)
+(1-\theta)\bar h(A_1,u_2),
\]
and
\[
\bar h(A_2,u_\theta)
\geq
\theta\bar h(A_2,u_1)
+(1-\theta)\bar h(A_2,u_2).
\]

Notice that
\[
\frac{\theta r_1}{r_\theta}
+
\frac{(1-\theta)r_2}{r_\theta}
=1.
\]

Using the concavity of $\bar h(A_1,\cdot)$, we obtain
\[
\frac{\bar h(A_1,u_\theta)}{r_\theta}
\geq
\frac{\theta r_1}{r_\theta}
\frac{\bar h(A_1,u_1)}{r_1}
+
\frac{(1-\theta)r_2}{r_\theta}
\frac{\bar h(A_1,u_2)}{r_2}.
\]
Since $\varphi_1$ is increasing and concave, Jensen's inequality
implies that
\[
\begin{aligned}
\varphi_1\left(
\frac{\bar h(A_1,u_\theta)}{r_\theta}
\right)
\geq{}&
\frac{\theta r_1}{r_\theta}
\varphi_1\left(
\frac{\bar h(A_1,u_1)}{r_1}
\right)+
\frac{(1-\theta)r_2}{r_\theta}
\varphi_1\left(
\frac{\bar h(A_1,u_2)}{r_2}
\right).
\end{aligned}
\]
Multiplying both sides by $\alpha$, we get
\[
\begin{aligned}
\alpha\varphi_1\left(
\frac{\bar h(A_1,u_\theta)}{r_\theta}
\right)
\geq{}&
\frac{\theta r_1}{r_\theta}
\alpha\varphi_1\left(
\frac{\bar h(A_1,u_1)}{r_1}
\right)+
\frac{(1-\theta)r_2}{r_\theta}
\alpha\varphi_1\left(
\frac{\bar h(A_1,u_2)}{r_2}
\right).
\end{aligned}
\]

Similarly, using the concavity and monotonicity of $\varphi_2$,
we obtain
\[
\begin{aligned}
\beta\varphi_2\left(
\frac{\bar h(A_2,u_\theta)}{r_\theta}
\right)
\geq{}&
\frac{\theta r_1}{r_\theta}
\beta\varphi_2\left(
\frac{\bar h(A_2,u_1)}{r_1}
\right)+
\frac{(1-\theta)r_2}{r_\theta}
\beta\varphi_2\left(
\frac{\bar h(A_2,u_2)}{r_2}
\right).
\end{aligned}
\]

Adding the above two inequalities, we have
\[
\begin{aligned}
&\alpha\varphi_1\left(
\frac{\bar h(A_1,u_\theta)}{r_\theta}
\right)
+
\beta\varphi_2\left(
\frac{\bar h(A_2,u_\theta)}{r_\theta}
\right)\\
\geq{}&
\frac{\theta r_1}{r_\theta}
\left[
\alpha\varphi_1\left(
\frac{\bar h(A_1,u_1)}{r_1}
\right)
+
\beta\varphi_2\left(
\frac{\bar h(A_2,u_1)}{r_1}
\right)
\right]\\
&+
\frac{(1-\theta)r_2}{r_\theta}
\left[
\alpha\varphi_1\left(
\frac{\bar h(A_1,u_2)}{r_2}
\right)
+
\beta\varphi_2\left(
\frac{\bar h(A_2,u_2)}{r_2}
\right)
\right].
\end{aligned}
\]

By the defining equation of the Orlicz co-sum, the right-hand
side is equal to
\[
\frac{\theta r_1}{r_\theta}
+
\frac{(1-\theta)r_2}{r_\theta}
=1.
\]
Consequently,
\[
\alpha\varphi_1\left(
\frac{\bar h(A_1,u_\theta)}{r_\theta}
\right)
+
\beta\varphi_2\left(
\frac{\bar h(A_2,u_\theta)}{r_\theta}
\right)
\geq 1.
\]

By Lemma~\ref{lem:unique-root}, the function
\[
r\longmapsto
\alpha\varphi_1\left(
\frac{\bar h(A_1,u_\theta)}{r}
\right)
+
\beta\varphi_2\left(
\frac{\bar h(A_2,u_\theta)}{r}
\right)
\]
is strictly decreasing on $(0,\infty)$ and takes the
value $1$ precisely at
$r=\bar h(A_\varphi,u_\theta)$.

Since its value at $r=r_\theta$ is greater than or equal
to $1$, we obtain
\[
\bar h(A_\varphi,u_\theta)\geq r_\theta.
\]
Consequently,
\[
\bar h(A_\varphi,u_\theta)
\geq
\theta\bar h(A_\varphi,u_1)
+(1-\theta)\bar h(A_\varphi,u_2).
\]
Thus, $\bar h(A_\varphi,\cdot)$ is concave on
$\operatorname{int}C^\circ$.
This completes the proof.
\end{proof}

\subsection{Monotonicity and Special Properties}
\leavevmode
\vspace{0.3cm}

We next establish the monotonicity of the Orlicz co-sum
with respect to its arguments.

\medskip

\noindent
\begin{lemma}\label{lem:orlicz-monotonicity}
Let $A_1,A_2,B_1,B_2$ be $C$-coconvex sets satisfying
\[
\bar h(A_i,u)\leq \bar h(B_i,u),
\qquad i=1,2,\quad u\in\Omega_C.
\]
Then
\[
\bar h(A_1\oplus_\varphi A_2,u)
\leq
\bar h(B_1\oplus_\varphi B_2,u),
\qquad u\in\Omega_C.
\]
\end{lemma}

\begin{proof}
Fix $u\in\Omega_C$, and put
\[
r=\bar h(B_1\oplus_\varphi B_2,u).
\]
By the assumptions and the monotonicity of $\varphi_1$ and
$\varphi_2$, we have
\[
\begin{aligned}
&\alpha\varphi_1\left(
\frac{\bar h(A_1,u)}{r}
\right)
+
\beta\varphi_2\left(
\frac{\bar h(A_2,u)}{r}
\right)\\
&\leq
\alpha\varphi_1\left(
\frac{\bar h(B_1,u)}{r}
\right)
+
\beta\varphi_2\left(
\frac{\bar h(B_2,u)}{r}
\right)
=1.
\end{aligned}
\]
By the definition of the Orlicz co-sum, we obtain
\[
\bar h(A_1\oplus_\varphi A_2,u)
\leq r
=
\bar h(B_1\oplus_\varphi B_2,u).
\]
This completes the proof.
\end{proof}

\medskip
In particular, by the normalization condition
\[
\alpha\varphi_1(1)+\beta\varphi_2(1)=1,
\]
if $A_1=A_2=A$, then
\[
\bar h(A_\varphi,u)=\bar h(A,u).
\]
Indeed, the defining equation is satisfied by
$\bar h(A,u)$, since
\[
\begin{aligned}
&\alpha\varphi_1\left(
\frac{\bar h(A,u)}{\bar h(A,u)}
\right)
+
\beta\varphi_2\left(
\frac{\bar h(A,u)}{\bar h(A,u)}
\right)\\
&=\alpha\varphi_1(1)+\beta\varphi_2(1)=1.
\end{aligned}
\]
By the uniqueness of the solution established in Lemma~3.1,
we conclude that
\[
\bar h(A_\varphi,u)=\bar h(A,u).
\]
Therefore,
\[
A\oplus_\varphi A=A.
\]

\subsection{Wulff Construction}
\leavevmode
\vspace{0.3cm}

By Lemmas~\ref{lem:unique-root} and
\ref{lem:orlicz-concavity}, together with the
positive one-homogeneity established above, the function
$\bar h(A_\varphi,\cdot)$ is positive, positively
one-homogeneous, and concave on
$\operatorname{int}C^\circ$.

We now verify that this function is the support function
of a nonempty closed convex subset of $C$. The
finite-positive-volume property will be established
in the following subsection.

Put
\[
f(u)=\bar h(A_\varphi,u),
\qquad u\in\operatorname{int}C^\circ,
\]
and define
\[
A_\varphi^\bullet
=
C\cap
\bigcap_{u\in\Omega_C}
\left\{
x\in\mathbb R^n:
\langle x,u\rangle\leq-f(u)
\right\}.
\]
Clearly, $A_\varphi^\bullet$ is a closed convex subset
of $C$.

We claim that
\[
h(A_\varphi^\bullet,u)=-f(u),
\qquad u\in\Omega_C.
\]

To prove this, let
\[
g(u)=-f(u),
\qquad u\in\operatorname{int}C^\circ.
\]
Since $f$ is concave and positively one-homogeneous,
$g$ is convex and positively one-homogeneous on
$\operatorname{int}C^\circ$.

Fix $u_0\in\Omega_C$. Since $g$ is a finite convex
function on the open convex set
$\operatorname{int}C^\circ$, there exists a
subgradient $x_0\in\partial g(u_0)$. Hence,
\[
g(v)\geq
g(u_0)+\langle x_0,v-u_0\rangle
\]
for all $v\in\operatorname{int}C^\circ$.

We next show that
\[
\langle x_0,u_0\rangle=g(u_0).
\]
For any $t>0$, we may take $v=tu_0$ in the
subgradient inequality. By the positive one-homogeneity
of $g$, we obtain
\[
tg(u_0)
\geq
g(u_0)+(t-1)\langle x_0,u_0\rangle.
\]
Taking $t>1$ gives
\[
g(u_0)\geq\langle x_0,u_0\rangle,
\]
whereas taking $0<t<1$ gives
\[
g(u_0)\leq\langle x_0,u_0\rangle.
\]
Therefore,
\[
\langle x_0,u_0\rangle=g(u_0).
\]

Substituting this identity into the subgradient
inequality, we get
\[
g(v)\geq\langle x_0,v\rangle,
\qquad
v\in\operatorname{int}C^\circ.
\]
Equivalently,
\[
\langle x_0,v\rangle\leq -f(v),
\qquad
v\in\operatorname{int}C^\circ.
\]

Since $f(v)>0$ on $\operatorname{int}C^\circ$,
we obtain
\[
\langle x_0,v\rangle\leq0,
\qquad v\in\operatorname{int}C^\circ.
\]
Since $\operatorname{int}C^\circ$ is dense in $C^\circ$,
the above inequality extends by continuity to every
$v\in C^\circ$. Hence,
\[
\langle x_0,v\rangle\leq0,
\qquad v\in C^\circ.
\]
By the bipolar theorem for closed convex cones,
$(C^\circ)^\circ=C$, and therefore $x_0\in C$.

Moreover, since both $f$ and the support function
are positively one-homogeneous, the inequalities
on $\Omega_C$ extend to all directions in
$\operatorname{int}C^\circ$ by positive scaling.

Thus, $x_0\in A_\varphi^\bullet$. In particular,
\[
\langle x_0,u_0\rangle
=g(u_0)=-f(u_0).
\]
By the definition of $A_\varphi^\bullet$, we also have
\[
h(A_\varphi^\bullet,u_0)\leq-f(u_0).
\]
Therefore,
\[
h(A_\varphi^\bullet,u_0)=-f(u_0).
\]

Since $u_0\in\Omega_C$ was arbitrary, we conclude that
\[
-h(A_\varphi^\bullet,u)
=
f(u)=\bar h(A_\varphi,u),
\qquad u\in\Omega_C.
\]
In particular, the preceding argument shows that
$A_\varphi^\bullet$ is nonempty. Moreover, it is closed
and convex by its definition.
Finally, we define
\[
A_\varphi=C\setminus A_\varphi^\bullet.
\]
The finiteness and positivity of its volume will be
established in the following subsection.

\subsection{Estimates for the Support Function}
\leavevmode
\vspace{0.3cm}

We now establish estimates for the support function of
the Orlicz co-sum.

\medskip

\noindent
\begin{lemma}\label{lem:orlicz-upper}
There exists a constant $\tau>0$, depending only on
$\alpha,\beta,\varphi_1$ and $\varphi_2$, such that
\[
\bar h(A_\varphi,u)
\leq
\tau\big(
\bar h(A_1,u)+\bar h(A_2,u)
\big)
\]
for all $u\in\Omega_C$.
\end{lemma}

\begin{proof}
Fix $u\in\Omega_C$, and put
\[
a_1=\bar h(A_1,u),\qquad
a_2=\bar h(A_2,u),\qquad
r=\bar h(A_\varphi,u).
\]
By the continuity of $\varphi_1$ and $\varphi_2$ at the origin
and the conditions
$\varphi_1(0)=\varphi_2(0)=0$, we can choose
$\tau>0$ sufficiently large such that
\[
\alpha\varphi_1\left(\frac{1}{\tau}\right)
+
\beta\varphi_2\left(\frac{1}{\tau}\right)
<1.
\]
Since
\[
a_i\leq a_1+a_2,\qquad i=1,2,
\]
and $\varphi_1,\varphi_2$ are increasing, we have
\[
\begin{aligned}
&\alpha\varphi_1\left(
\frac{a_1}{\tau(a_1+a_2)}
\right)
+
\beta\varphi_2\left(
\frac{a_2}{\tau(a_1+a_2)}
\right)\\
&\leq
\alpha\varphi_1\left(\frac{1}{\tau}\right)
+
\beta\varphi_2\left(\frac{1}{\tau}\right)
<1.
\end{aligned}
\]
By the definition of the Orlicz co-sum, it follows that
\[
r<\tau(a_1+a_2).
\]
This proves the lemma.
\end{proof}

\medskip

\noindent
\begin{lemma} \label{lem:orlicz-lower}
There exists a constant $c>0$, depending only on
$\alpha,\beta,\varphi_1$ and $\varphi_2$, such that
\[
\bar h(A_\varphi,u)
\geq
c\max\{
\bar h(A_1,u),\bar h(A_2,u)
\}
\]
for all $u\in\Omega_C$.
\end{lemma}

\begin{proof}
Fix $u\in\Omega_C$, and put
\[
a_1=\bar h(A_1,u),\qquad
a_2=\bar h(A_2,u),\qquad
r=\bar h(A_\varphi,u).
\]
Since
\[
\lim_{t\to\infty}\varphi_i(t)=+\infty,
\qquad i=1,2,
\]
we can choose $c>0$ sufficiently small such that
\[
\alpha\varphi_1\left(\frac{1}{c}\right)>1,
\qquad
\beta\varphi_2\left(\frac{1}{c}\right)>1.
\]
Let
\[
a^*=\max\{a_1,a_2\}.
\]

If $a_1=a^*$, then, by the monotonicity of $\varphi_1$ and
$\varphi_2$, we have
\[
\begin{aligned}
&\alpha\varphi_1\left(\frac{a_1}{ca^*}\right)
+
\beta\varphi_2\left(\frac{a_2}{ca^*}\right)\geq
\alpha\varphi_1\left(\frac{1}{c}\right)>1.
\end{aligned}
\]
Similarly, if $a_2=a^*$, then
\[
\begin{aligned}
&\alpha\varphi_1\left(\frac{a_1}{ca^*}\right)
+
\beta\varphi_2\left(\frac{a_2}{ca^*}\right)\geq
\beta\varphi_2\left(\frac{1}{c}\right)>1.
\end{aligned}
\]
In either case, the defining expression at $r=ca^*$
is strictly greater than $1$. Since this expression is
strictly decreasing in its denominator and equals $1$
at $r=\bar h(A_\varphi,u)$, we obtain
\[
r\geq ca^*.
\]
This proves the lemma.
\end{proof}

\subsection{Finiteness of the Volume}
\leavevmode
\vspace{0.3cm}

We now use the preceding estimates to establish a sufficient
condition for the Orlicz co-sum to have finite positive volume.

Recall that the ordinary co-sum of two $C$-coconvex sets is
denoted by $A_1\oplus A_2$, and its support function satisfies
\[
\bar h(A_1\oplus A_2,u)
=
\bar h(A_1,u)+\bar h(A_2,u),
\qquad u\in\Omega_C.
\]

\begin{theorem}\label{thm:orlicz-volume}
Let $A_1,A_2$ be $C$-coconvex sets with finite positive
volumes. Suppose, in addition, that their ordinary co-sum
$A_1\oplus A_2$ is a $C$-coconvex set with finite positive
volume. Then the Orlicz co-sum $A_\varphi$ is a
$C$-coconvex set with finite positive volume.
\end{theorem}

\begin{proof}
By Lemmas~\ref{lem:orlicz-upper} and
\ref{lem:orlicz-lower}, there exist constants $c,\tau>0$
such that
\[
\max\{
\bar h(A_1,u),\bar h(A_2,u)
\}
\leq
\frac{1}{c}\bar h(A_\varphi,u)
\]
and
\[
\bar h(A_\varphi,u)
\leq
\tau\big(
\bar h(A_1,u)+\bar h(A_2,u)
\big)
\]
for all $u\in\Omega_C$.

In particular,
\[
\bar h(A_\varphi,u)\geq c\bar h(A_1,u).
\]
By the relation between the support functions of
$C$-coconvex sets and their $C$-close sets, this implies
\[
A_\varphi^\bullet\subseteq(cA_1)^\bullet,
\]
and hence
\[
cA_1\subseteq A_\varphi.
\]

On the other hand, by the upper estimate and the support
function relation for the ordinary co-sum, we have
\[
\begin{aligned}
\bar h(A_\varphi,u)
&\leq
\tau\big(
\bar h(A_1,u)+\bar h(A_2,u)
\big)\\
&=
\tau\bar h(A_1\oplus A_2,u).
\end{aligned}
\]
Consequently,
\[
(A_\varphi)^\bullet
\supseteq
\big(\tau(A_1\oplus A_2)\big)^\bullet,
\]
which yields
\[
A_\varphi\subseteq\tau(A_1\oplus A_2).
\]

Taking volumes in the above inclusions and using the
homogeneity of $n$-dimensional volume, we obtain
\[
c^nV_n(A_1)
\leq
V_n(A_\varphi)
\leq
\tau^nV_n(A_1\oplus A_2).
\]

Since $A_1$ and $A_1\oplus A_2$ have finite positive
volumes, the above inequalities yield
\[
0<c^nV_n(A_1)
\leq V_n(A_\varphi)
\leq \tau^nV_n(A_1\oplus A_2)<\infty.
\]
Therefore,
\[
0<V_n(A_\varphi)<\infty.
\]
This completes the proof.
\end{proof}

We now show that the Orlicz co-sum includes the
weighted $L_p$ co-sum and the ordinary weighted
co-sum as special cases.

\medskip

\noindent
\textbf{Remark 3.1.}
Let $0<p<1$ and $0<\lambda<1$. If
\[
\varphi_1(t)=\varphi_2(t)=t^p,
\qquad
\alpha=1-\lambda,\quad \beta=\lambda,
\]
then the defining equation of the Orlicz co-sum gives
\[
(1-\lambda)
\frac{\bar h(A_1,u)^p}{\bar h(A_\varphi,u)^p}
+
\lambda
\frac{\bar h(A_2,u)^p}{\bar h(A_\varphi,u)^p}
=1.
\]
Consequently,
\[
\bar h(A_\varphi,u)
=
\left[
(1-\lambda)\bar h(A_1,u)^p
+
\lambda\bar h(A_2,u)^p
\right]^{1/p}.
\]
Thus, the Orlicz co-sum includes the $L_p$ co-sum
of $C$-coconvex sets as a special case.

\medskip

\noindent
\textbf{Remark 3.2.}
The ordinary weighted co-sum can be formally recovered by
taking
\[
\varphi_1(t)=\varphi_2(t)=t,
\qquad
\alpha=1-\lambda,\quad\beta=\lambda,
\]
where $0<\lambda<1$.
In this case, the defining equation gives
\[
(1-\lambda)
\frac{\bar h(A_1,u)}{\bar h(A_\varphi,u)}
+
\lambda
\frac{\bar h(A_2,u)}{\bar h(A_\varphi,u)}
=1.
\]
Hence,
\[
\bar h(A_\varphi,u)
=
(1-\lambda)\bar h(A_1,u)
+
\lambda\bar h(A_2,u).
\]
This is precisely the support function of the ordinary
weighted co-sum. Notice that the functions in this case are linear
rather than strictly concave. Hence, this case is
considered separately from the strictly concave
Orlicz setting.

\section{Orlicz Minkowski Inequality}

\subsection{Orlicz Mixed Volumes}
\leavevmode
\vspace{0.3cm}

Let $A,B$ be two $C$-coconvex sets. For a continuous,
strictly increasing, and concave function
$\varphi:[0,\infty)\to[0,\infty)$ satisfying $\varphi(0)=0$,
we define the Orlicz mixed volume by
\[
\overline{V}_\varphi(A,B)
=
\frac{1}{n}
\int_{\Omega_C}
\bar h(A,u)
\varphi\left(
\frac{\bar h(B,u)}{\bar h(A,u)}
\right)
\,d\overline{S}_{n-1}(A,u).
\]

In particular, for the functions $\varphi_1$ and $\varphi_2$
introduced in Section~3, we define the weighted Orlicz mixed
volume by
\[
\bar V_\varphi^{\alpha,\beta}(A;B_1,B_2)
=
\alpha \bar V_{\varphi_1}(A,B_1)
+
\beta \bar V_{\varphi_2}(A,B_2).
\]
Equivalently,
\[
\begin{aligned}
\bar V_\varphi^{\alpha,\beta}(A;B_1,B_2)
={}&
\frac{\alpha}{n}
\int_{\Omega_C}
\bar h(A,u)
\varphi_1\left(
\frac{\bar h(B_1,u)}{\bar h(A,u)}
\right)
\,d\bar S_{n-1}(A,u)\\
&+
\frac{\beta}{n}
\int_{\Omega_C}
\bar h(A,u)
\varphi_2\left(
\frac{\bar h(B_2,u)}{\bar h(A,u)}
\right)
\,d\bar S_{n-1}(A,u).
\end{aligned}
\]

When $\varphi(t)=t^p$, where $0<p<1$, the above definition
becomes
\[
\begin{aligned}
\overline{V}_\varphi(A,B)
&=
\frac{1}{n}
\int_{\Omega_C}
\bar h(A,u)
\left(
\frac{\bar h(B,u)}{\bar h(A,u)}
\right)^p
\,d\overline{S}_{n-1}(A,u)\\
&=
\frac{1}{n}
\int_{\Omega_C}
\bar h(B,u)^p
\bar h(A,u)^{1-p}
\,d\overline{S}_{n-1}(A,u).
\end{aligned}
\]
This is precisely the $L_p$ mixed volume for
$C$-coconvex sets.

According to the volume formula, we define
\[
d\nu_A(u)
=
\frac{\bar h(A,u)}{nV_n(A)}
\,d\overline{S}_{n-1}(A,u).
\]

For every nonnegative measurable function $g$ for which
the integral is finite, we have
\[
\int_{\Omega_C}g(u)\,d\nu_A(u)
=
\frac{1}{nV_n(A)}
\int_{\Omega_C}
g(u)\bar h(A,u)\,d\bar S_{n-1}(A,u).
\]

It follows that
\[
\begin{aligned}
\int_{\Omega_C}d\nu_A(u)
&=
\frac{1}{nV_n(A)}
\int_{\Omega_C}
\bar h(A,u)\,d\overline{S}_{n-1}(A,u)\\
&=1.
\end{aligned}
\]
Thus, $\nu_A$ is a probability measure.

\subsection{ Orlicz Minkowski Inequality}
\leavevmode
\vspace{0.3cm}

\begin{theorem}\label{thm:orlicz-minkowski}
Let $A,B$ be two $C$-coconvex sets with finite positive
volumes, and let
$\varphi:[0,\infty)\to[0,\infty)$ be a continuous,
strictly increasing, and concave function satisfying
$\varphi(0)=0$. Then
\[
\overline{V}_\varphi(A,B)
\leq
V_n(A)
\varphi\left(
\left(\frac{V_n(B)}{V_n(A)}\right)^{1/n}
\right).
\]
Equality holds if and only if
\[
A=\gamma B,\qquad \gamma>0.
\]
\end{theorem}

\begin{proof}
According to the definition of the Orlicz mixed volume and
the definition of the probability measure $\nu_A$, we have
\[
\begin{aligned}
\frac{\overline{V}_\varphi(A,B)}{V_n(A)}
&=
\frac{1}{nV_n(A)}
\int_{\Omega_C}
\bar h(A,u)
\varphi\left(
\frac{\bar h(B,u)}{\bar h(A,u)}
\right)
\,d\overline{S}_{n-1}(A,u)\\
&=
\int_{\Omega_C}
\varphi\left(
\frac{\bar h(B,u)}{\bar h(A,u)}
\right)
\,d\nu_A(u).
\end{aligned}
\]
Since $\varphi$ is concave, Jensen's inequality gives
\[
\begin{aligned}
\frac{\overline{V}_\varphi(A,B)}{V_n(A)}
\leq
\varphi\left(
\int_{\Omega_C}
\frac{\bar h(B,u)}{\bar h(A,u)}
\,d\nu_A(u)
\right).
\end{aligned}
\]

Next, by the definition of $\nu_A$, we have
\[
\begin{aligned}
&\int_{\Omega_C}
\frac{\bar h(B,u)}{\bar h(A,u)}
\,d\nu_A(u)\\
&=
\frac{1}{nV_n(A)}
\int_{\Omega_C}
\bar h(B,u)\,d\overline{S}_{n-1}(A,u).
\end{aligned}
\]
By the classical Minkowski inequality for
$C$-coconvex sets,
\[
\frac{1}{n}
\int_{\Omega_C}
\bar h(B,u)\,d\overline{S}_{n-1}(A,u)
\leq
V_n(A)^{\frac{n-1}{n}}
V_n(B)^{\frac{1}{n}}.
\]
Consequently,
\[
\int_{\Omega_C}
\frac{\bar h(B,u)}{\bar h(A,u)}
\,d\nu_A(u)
\leq
\left(
\frac{V_n(B)}{V_n(A)}
\right)^{1/n}.
\]
Since $\varphi$ is increasing, we obtain
\[
\overline{V}_\varphi(A,B)
\leq
V_n(A)
\varphi\left(
\left(\frac{V_n(B)}{V_n(A)}\right)^{1/n}
\right).
\]

We now consider the equality condition.

Put
\[
m=
\int_{\Omega_C}
\frac{\bar h(B,u)}{\bar h(A,u)}
\,d\nu_A(u)
\]
and
\[
R=
\left(\frac{V_n(B)}{V_n(A)}\right)^{1/n}.
\]
The preceding argument gives
\[
\frac{\bar V_\varphi(A,B)}{V_n(A)}
\leq
\varphi(m)
\leq
\varphi(R).
\]

Suppose that equality holds in the Orlicz Minkowski
inequality. Then equality must hold in both inequalities
above. In particular,
$\varphi(m)=\varphi(R).$
Since $\varphi$ is strictly increasing, we obtain $m=R$.

Consequently, equality holds in the classical Minkowski
inequality for $C$-coconvex sets. By its equality condition,
there exists $\gamma>0$ such that $A=\gamma B.$

Conversely, suppose that
$A=\gamma B,\gamma>0.$

By the positive homogeneity of the support functions,
the ratio
\[
\frac{\bar h(B,u)}{\bar h(A,u)}
\]
is constant on $\Omega_C$. Hence, equality holds in
Jensen's inequality and in the classical Minkowski
inequality. Therefore, equality holds in the Orlicz
Minkowski inequality.

This completes the proof.
\end{proof}

\begin{corollary}
Let $A,B_1,B_2$ be $C$-coconvex sets with finite positive
volumes. Suppose that $\varphi_1$ and $\varphi_2$ satisfy
the assumptions of Theorem~4.1. Then
\[
\begin{aligned}
&\alpha \overline{V}_{\varphi_1}(A,B_1)
+\beta \overline{V}_{\varphi_2}(A,B_2)\leq
V_n(A)\left[
\alpha\varphi_1\left(
\left(\frac{V_n(B_1)}{V_n(A)}\right)^{1/n}
\right)
+
\beta\varphi_2\left(
\left(\frac{V_n(B_2)}{V_n(A)}\right)^{1/n}
\right)
\right].
\end{aligned}
\]
Since $\alpha,\beta>0$, equality holds if and only if
\[
A=\gamma_1B_1=\gamma_2B_2
\]
for some $\gamma_1,\gamma_2>0.$
\end{corollary}

\begin{proof}
Applying Theorem~4.1 to $(A,B_1)$ with $\varphi_1$,
we obtain
\[
\overline{V}_{\varphi_1}(A,B_1)
\leq
V_n(A)\varphi_1\left(
\left(\frac{V_n(B_1)}{V_n(A)}\right)^{1/n}
\right).
\]
Similarly, applying Theorem~4.1 to $(A,B_2)$ with
$\varphi_2$, we obtain
\[
\overline{V}_{\varphi_2}(A,B_2)
\leq
V_n(A)\varphi_2\left(
\left(\frac{V_n(B_2)}{V_n(A)}\right)^{1/n}
\right).
\]
Multiplying the first inequality by $\alpha$ and the
second by $\beta$, and adding them, we obtain the desired
inequality.

The equality condition follows from the equality conditions
in the two applications of Theorem~4.1.
\end{proof}

Let $\varphi(t)=t^p$, where $0<p<1$. By the definition of the Orlicz
mixed volume and the inequality just proved, we obtain
\[
\begin{aligned}
\overline{V}_p(A,B)
&\leq V_n(A)
\left(\frac{V_n(B)}{V_n(A)}\right)^{p/n}\\
&=V_n(A)^{1-p/n}V_n(B)^{p/n}.
\end{aligned}
\]
Raising both sides to the $n$-th power, we obtain
\begin{equation*}
\overline{V}_p(A,B)^n\leq V_n(A)^{n-p}V_n(B)^p.
\end{equation*}
This is the $L_p$ Minkowski inequality for
$C$-coconvex sets.

\section{Orlicz Brunn--Minkowski Inequality}

Having established Theorem 4.1, we now use the Orlicz mixed volume to prove
the Orlicz Brunn--Minkowski inequality.

\subsection{Orlicz Brunn--Minkowski Inequality}

\begin{theorem}
Let $A_1,A_2$ be two $C$-coconvex sets with finite positive
volumes. Suppose that their ordinary co-sum
$A_1\oplus A_2$ is also a $C$-coconvex set with finite
positive volume. Let $A_\varphi$ be their Orlicz co-sum
defined in Definition~3.1. Then, by Theorem~3.6,
$A_\varphi$ has finite positive volume, and
\[
\begin{aligned}
&\alpha\varphi_1\left(
\left(\frac{V_n(A_1)}{V_n(A_\varphi)}\right)^{1/n}
\right)\quad+
\beta\varphi_2\left(
\left(\frac{V_n(A_2)}{V_n(A_\varphi)}\right)^{1/n}
\right)
\geq 1.
\end{aligned}
\]
If equality holds, then
\[
A_1=\gamma A_2,\qquad \gamma>0.
\]
Conversely, if $A_1$ and $A_2$ are positive dilates
of each other, equality holds.
\end{theorem}

\begin{proof}
By the defining equation of the Orlicz co-sum, we have
\[
\begin{aligned}
&\alpha\varphi_1\left(
\frac{\bar h(A_1,u)}{\bar h(A_\varphi,u)}
\right)
+
\beta\varphi_2\left(
\frac{\bar h(A_2,u)}{\bar h(A_\varphi,u)}
\right)
=1.
\end{aligned}
\]
Multiplying both sides by
\[
\frac{1}{n}\bar h(A_\varphi,u)
\,d\overline{S}_{n-1}(A_\varphi,u)
\]
and integrating over $\Omega_C$, we obtain
\[
\begin{aligned}
V_n(A_\varphi)
={}&
\alpha \overline{V}_{\varphi_1}(A_\varphi,A_1)\\
&+
\beta \overline{V}_{\varphi_2}(A_\varphi,A_2),
\end{aligned}
\]
where
\[
\begin{aligned}
\overline{V}_{\varphi_i}(A_\varphi,A_i)
=
\frac{1}{n}
\int_{\Omega_C}
&\bar h(A_\varphi,u)\cdot
\varphi_i\left(
\frac{\bar h(A_i,u)}{\bar h(A_\varphi,u)}
\right)
\,d\overline{S}_{n-1}(A_\varphi,u),
\end{aligned}
\]
for $i=1,2$.

We now apply Theorem~4.1 separately to the two mixed
volumes on the right-hand side. For the first mixed volume,
we have
\[
\begin{aligned}
\overline{V}_{\varphi_1}(A_\varphi,A_1)
\leq
V_n(A_\varphi)
\varphi_1\left(
\left(
\frac{V_n(A_1)}{V_n(A_\varphi)}
\right)^{1/n}
\right).
\end{aligned}
\]
Similarly,
\[
\begin{aligned}
\overline{V}_{\varphi_2}(A_\varphi,A_2)
\leq
V_n(A_\varphi)
\varphi_2\left(
\left(
\frac{V_n(A_2)}{V_n(A_\varphi)}
\right)^{1/n}
\right).
\end{aligned}
\]

Multiplying the first inequality by $\alpha$ and the second
by $\beta$, and adding them, we obtain
\[
\begin{aligned}
V_n(A_\varphi)
\leq{}&
\alpha V_n(A_\varphi)
\varphi_1\left(
\left(
\frac{V_n(A_1)}{V_n(A_\varphi)}
\right)^{1/n}
\right)+
\beta V_n(A_\varphi)
\varphi_2\left(
\left(
\frac{V_n(A_2)}{V_n(A_\varphi)}
\right)^{1/n}
\right).
\end{aligned}
\]
Since $V_n(A_\varphi)>0$, dividing both sides by
$V_n(A_\varphi)$, we obtain
\[
\begin{aligned}
&\alpha\varphi_1\left(
\left(
\frac{V_n(A_1)}{V_n(A_\varphi)}
\right)^{1/n}
\right)\quad+
\beta\varphi_2\left(
\left(
\frac{V_n(A_2)}{V_n(A_\varphi)}
\right)^{1/n}
\right)
\geq 1.
\end{aligned}
\]

We now consider the equality condition.

Suppose first that equality holds in the above inequality.
Since $\alpha,\beta>0$ and both inequalities obtained from
Theorem~4.1 have nonnegative differences, equality in their
weighted sum implies equality in both inequalities.
By the equality condition in Theorem~4.1, there exist
$\gamma_1,\gamma_2>0$ such that
\[
A_\varphi=\gamma_1 A_1
\qquad\text{and}\qquad
A_\varphi=\gamma_2 A_2.
\]
It follows that
\[
A_1=\gamma A_2
\]
for some $\gamma>0$.

Conversely, suppose that
\[
A_1=\gamma A_2
\]
for some $\gamma>0$. By the positive homogeneity of the
support functions, the defining equation of the Orlicz
co-sum implies that $A_\varphi$ is a positive dilate
of $A_2$. Thus, both applications of Theorem~4.1 attain
equality. Consequently, equality holds in the
Orlicz Brunn--Minkowski inequality.

This completes the proof.
\end{proof}

\subsection{Equivalence of the Orlicz Minkowski and
Brunn--Minkowski Inequalities}
\leavevmode
\vspace{0.3cm}

In the preceding sections, we established the Orlicz Minkowski inequality and used it to derive the Orlicz Brunn--Minkowski inequality. In this subsection, we prove the converse implication and show that, under suitable differentiability and first-variation assumptions, the two inequalities are equivalent.

Let $\psi:[0,\infty)\to[0,\infty)$ be continuous,
strictly increasing, and strictly concave, satisfying
\[
\psi(0)=0,\qquad \psi(1)=1,
\]
and
\[
\lim_{t\to\infty}\psi(t)=\infty.
\]
Moreover, assume that
$\psi\in C^1((0,\infty))$ and
\[
\psi'(1)>0.
\]

Let $A,B$ be two $C$-coconvex sets with finite positive
volumes. Assume also that their ordinary co-sum
$A\oplus B$ is a $C$-coconvex set with finite positive
volume. For \(0<\varepsilon<1\), set
\[
\alpha=1-\varepsilon,\qquad \beta=\varepsilon,
\]
and take
\[
\varphi_1=\varphi_2=\psi.
\]
Thus, the corresponding weighted Orlicz co-sum \(A_\varepsilon=A\oplus_{\varphi}B\) is defined by
\[
(1-\varepsilon)\psi\left(
\frac{\bar h(A,u)}{\bar h(A_\varepsilon,u)}
\right)
+\varepsilon\psi\left(
\frac{\bar h(B,u)}{\bar h(A_\varepsilon,u)}
\right)=1,
\qquad u\in\Omega_C.
\]

We assume that $A_\varepsilon$ is a $C$-coconvex set
with finite positive volume for all sufficiently small
$\varepsilon>0$. Moreover, we assume that
$\bar h(A_\varepsilon,u)$ is differentiable with respect
to $\varepsilon$ at $\varepsilon=0^+$ for every
$u\in\Omega_C$.

We further assume that the first variation of the
support function is integrable with respect to
$\bar S_{n-1}(A,\cdot)$ and that the volume functional
satisfies the first-variation formula
\eqref{eq:first-variation}. Finally, we assume that
\[
V_n(A_\varepsilon)\longrightarrow V_n(A)
\qquad\text{as }\varepsilon\to0^+.
\]

By the definition of the Orlicz co-sum, we have
\[
(1-\varepsilon)\psi\left(
\frac{\bar h(A,u)}{\bar h(A_\varepsilon,u)}
\right)
+\varepsilon\psi\left(
\frac{\bar h(B,u)}{\bar h(A_\varepsilon,u)}
\right)=1.
\tag{5.1}
\]

We first calculate the first variation of \(\bar h(A_\varepsilon,u)\) at \(\varepsilon=0\). Put
\[
s_\varepsilon(u)=
\frac{\bar h(A_\varepsilon,u)}{\bar h(A,u)},
\qquad
q(u)=\frac{\bar h(B,u)}{\bar h(A,u)}.
\tag{5.2}
\]
Then (5.1) becomes
\[
(1-\varepsilon)\psi\left(\frac{1}{s_\varepsilon(u)}\right)
+\varepsilon\psi\left(\frac{q(u)}{s_\varepsilon(u)}\right)=1.
\tag{5.3}
\]

At \(\varepsilon=0\), the limiting equation is
\[
\psi\left(\frac{1}{s_0(u)}\right)=1.
\]
Since \(\psi\) is strictly increasing and \(\psi(1)=1\), we obtain
\[
s_0(u)=1.
\tag{5.4}
\]

For each fixed $u\in\Omega_C$, define
\[
F(\varepsilon,s)
=
(1-\varepsilon)\psi\left(\frac{1}{s}\right)
+
\varepsilon\psi\left(\frac{q(u)}{s}\right)-1.
\]
Since
\[
\frac{\partial F}{\partial s}(0,1)
=-\psi'(1)\neq0,
\]
the implicit function theorem applies near
$(\varepsilon,s)=(0,1)$. Therefore,
$s_\varepsilon(u)$ is differentiable at
$\varepsilon=0$.

Differentiating (5.3) with respect to \(\varepsilon\) at \(\varepsilon=0\), and using (5.4), gives
\[
-\psi(1)-\psi'(1)s'_0(u)+\psi(q(u))=0.
\]
Since \(\psi(1)=1\), it follows that
\[
s'_0(u)=\frac{\psi(q(u))-1}{\psi'(1)}.
\]
Consequently,
\[
\left.
\frac{\partial}{\partial\varepsilon}
\bar h(A_\varepsilon,u)
\right|_{\varepsilon=0}
=
\frac{\bar h(A,u)}{\psi'(1)}
\left[
\psi\left(\frac{\bar h(B,u)}{\bar h(A,u)}\right)-1
\right].
\tag{5.5}\label{eq:orlicz-first-variation}
\]

We now use the assumed first-variation formula
for the volume of $C$-coconvex sets:
\[
\label{eq:first-variation}
\left.
\frac{d}{d\varepsilon}V_n(A_\varepsilon)
\right|_{\varepsilon=0^+}
=
\int_{\Omega_C}
\left.
\frac{\partial}{\partial\varepsilon}
\bar h(A_\varepsilon,u)
\right|_{\varepsilon=0^+}
\,d\bar S_{n-1}(A,u).
\tag{5.6}
\]

Substituting \eqref{eq:orlicz-first-variation}
into \eqref{eq:first-variation}, we obtain, 
\[
\begin{aligned}
\left.
\frac{d}{d\varepsilon}V_n(A_\varepsilon)
\right|_{\varepsilon=0}
&=
\frac{1}{\psi'(1)}
\int_{\Omega_C}
\bar h(A,u)
\left[
\psi\left(
\frac{\bar h(B,u)}{\bar h(A,u)}
\right)-1
\right]
\,d\overline{S}_{n-1}(A,u)\\
&=
\frac{n}{\psi'(1)}
\left[\bar{V}_\psi(A,B)-V_n(A)\right],
\end{aligned}
\tag{5.7}
\]
where
\[
\overline{V}_\psi(A,B)
=
\frac{1}{n}
\int_{\Omega_C}
\bar h(A,u)
\psi\left(
\frac{\bar h(B,u)}{\bar h(A,u)}
\right)
\,d\overline{S}_{n-1}(A,u).
\]

For convenience, put
\begin{equation}
x=
\frac{1}{\psi'(1)}
\left[
\frac{\overline V_\psi(A,B)}{V_n(A)}-1
\right].
\tag{5.8}\label{eq:x-definition}
\end{equation}

It follows from \eqref{eq:first-variation} and
\eqref{eq:orlicz-first-variation} that
\[
\left.
\frac{d}{d\varepsilon}V_n(A_\varepsilon)
\right|_{\varepsilon=0^+}
=
nV_n(A)x,
\]
where
\[
\left.
\frac{\partial}{\partial\varepsilon}
\bar h(A_\varepsilon,u)
\right|_{\varepsilon=0^+}
=
\frac{\bar h(A,u)}{\psi'(1)}
\left[
\psi\left(
\frac{\bar h(B,u)}{\bar h(A,u)}
\right)-1
\right].
\]

Consequently,
\begin{equation}
V_n(A_\varepsilon)
=
V_n(A)\left(1+nx\varepsilon+o(\varepsilon)\right)
\qquad\text{as }\varepsilon\to0^+.
\tag{5.9}\label{eq:volume-expansion}
\end{equation}

We now use the assumed Orlicz Brunn--Minkowski inequality. Applying it to \(A_1=A\), \(A_2=B\), with
\[
\alpha=1-\varepsilon,\qquad
\beta=\varepsilon,\qquad
\varphi_1=\varphi_2=\psi,
\]
we obtain
\[
\begin{aligned}
&(1-\varepsilon)
\psi\left(
\left(\frac{V_n(A)}{V_n(A_\varepsilon)}\right)^{1/n}
\right)+
\varepsilon
\psi\left(
\left(\frac{V_n(B)}{V_n(A_\varepsilon)}\right)^{1/n}
\right)
\geq 1.
\end{aligned}
\tag{5.10}
\]

By \eqref{eq:volume-expansion}, as
$\varepsilon\to0^+$, we have
\[
V_n(A_\varepsilon)
=
V_n(A)\left(1+nx\varepsilon+o(\varepsilon)\right).
\]
Consequently,
\[
\left(\frac{V_n(A)}{V_n(A_\varepsilon)}\right)^{1/n}
=
1-x\varepsilon+o(\varepsilon).
\]
Since \(\psi\) is differentiable at \(1\), we have
\[
\psi\left(
\left(\frac{V_n(A)}{V_n(A_\varepsilon)}\right)^{1/n}
\right)
=
1-\psi'(1)x\varepsilon+o(\varepsilon).
\tag{5.11}
\]

On the other hand, the continuity of \(\psi\) and the convergence
\(V_n(A_\varepsilon)\to V_n(A)\) imply
\[
\psi\left(
\left(\frac{V_n(B)}{V_n(A_\varepsilon)}\right)^{1/n}
\right)
=
\psi\left(
\left(\frac{V_n(B)}{V_n(A)}\right)^{1/n}
\right)+o(1).
\tag{5.12}
\]

Substituting (5.11) and (5.12) into (5.10), and expanding, we obtain
\[
1+\varepsilon
\left[
-1-\psi'(1)x+
\psi\left(
\left(\frac{V_n(B)}{V_n(A)}\right)^{1/n}
\right)
\right]
+o(\varepsilon)
\geq 1.
\]
Subtracting \(1\), dividing by \(\varepsilon>0\), and letting
\(\varepsilon\to0^+\), we arrive at
\[
\psi'(1)x
\leq
\psi\left(
\left(\frac{V_n(B)}{V_n(A)}\right)^{1/n}
\right)-1.
\tag{5.13}\label{eq:5.13}
\]

Finally, substituting \eqref{eq:x-definition}
into \eqref{eq:5.13}, we obtain
\[
\frac{\overline V_\psi(A,B)}{V_n(A)}-1
\leq
\psi\left(
\left(\frac{V_n(B)}{V_n(A)}\right)^{1/n}
\right)-1.
\]
Therefore,
\[
\overline V_\psi(A,B)
\leq
V_n(A)\,
\psi\left(
\left(\frac{V_n(B)}{V_n(A)}\right)^{1/n}
\right).
\]
This is precisely the Orlicz Minkowski inequality.

We have thus proved that, under the above
differentiability, admissibility, and first-variation
assumptions, the Orlicz Brunn--Minkowski inequality
implies the corresponding Orlicz Minkowski inequality
for the common Orlicz function $\psi$.

Conversely, the Orlicz Brunn--Minkowski inequality
follows from the corresponding Orlicz Minkowski
inequality by applying it to the two mixed volumes
associated with the Orlicz co-sum.

Therefore, for every normalized function $\psi$
satisfying the above assumptions, the corresponding
Orlicz Minkowski inequality and Orlicz
Brunn--Minkowski inequality are equivalent,
provided that the admissibility and first-variation
assumptions hold.

In particular, let
\[
\varphi_1(t)=t^p,\qquad
\varphi_2(t)=t^p,\qquad
\alpha=1-\lambda,\qquad
\beta=\lambda,
\qquad 0<p<1,\quad 0<\lambda<1.
\]
Then the defining equation of the Orlicz co-sum becomes
\[
(1-\lambda)
\frac{\bar h(A_1,u)^p}{\bar h(A_\varphi,u)^p}
+
\lambda
\frac{\bar h(A_2,u)^p}{\bar h(A_\varphi,u)^p}
=1.
\]
Therefore,
\[
\bar h(A_\varphi,u)^p
=
(1-\lambda)\bar h(A_1,u)^p
+\lambda\bar h(A_2,u)^p.
\]
Substituting this into the Orlicz Brunn--Minkowski inequality, we obtain
\[
(1-\lambda)
\left(\frac{V_n(A_1)}{V_n(A_\varphi)}\right)^{p/n}
+
\lambda
\left(\frac{V_n(A_2)}{V_n(A_\varphi)}\right)^{p/n}
\geq 1.
\]
Rearranging, we get
\[
V_n(A_\varphi)^{p/n}
\leq
(1-\lambda)V_n(A_1)^{p/n}
+\lambda V_n(A_2)^{p/n}.
\]
This is precisely the weighted \(L_p\) Brunn--Minkowski inequality for \(C\)-coconvex sets.

\end{document}